\documentclass[12pt,oneside,british,a4wide]{amsart}
\usepackage{amsmath, amssymb,verbatim,appendix}
\usepackage{hyperref}
\usepackage[mathscr]{eucal}
\usepackage{amscd}
\usepackage{amsthm}
\usepackage{stmaryrd}
\usepackage{enumerate}
\usepackage{comment}
\usepackage[latin1]{inputenc} 
\usepackage{tikz}
\usetikzlibrary{shapes,arrows}
\usepackage{cite}
\usepackage{url}

\makeatletter
\newcommand{\dotminus}{\mathbin{\text{\@dotminus}}}

\newcommand{\@dotminus}{%
  \ooalign{\hidewidth\raise1ex\hbox{.}\hidewidth\cr$\m@th-$\cr}%
}
\makeatother

\usepackage{setspace,a4wide,color,xcolor,graphicx}

\newtheorem{theorem}{Theorem}[section]
\newtheorem{lemma}[theorem]{Lemma}
\newtheorem{corollary}[theorem]{Corollary}

\newtheorem{fact}[theorem]{Fact}

\theoremstyle{definition}

\newtheorem{definition}[theorem]{Definition}
\newtheorem{notation}[theorem]{Notation}

\def\e{\epsilon}

\usetikzlibrary{decorations.pathreplacing}

\newcommand{\abar}{\bar{a}}
\newcommand{\bbar}{\bar{b}}
\newcommand{\cbar}{\bar{c}}
\newcommand{\dbar}{\bar{d}}

\newcommand{\ubar}{\bar{u}}
\newcommand{\vbar}{\bar{v}}

\newcommand{\xbar}{\bar{x}}

\newcommand{\VC}{\textnormal{VC}}

\newcommand{\calB}{\mathcal{B}}

\newcommand{\calP}{\mathcal{P}}

\newcommand{\calQ}{\mathcal{Q}}
\newcommand{\calR}{\mathcal{R}}

\newcommand{\qf}{{\mathrm{qftp}}}

\newcommand{\poly}{{\mathrm{poly}}}

\title{A polynomial bound on Shelah 2-rank} 
\date{}

\begin{document}
\author{C.Terry }
\thanks{The author was partially supported by NSF CAREER Award DMS-2509647 and a Sloan Research Fellowship. The author acknowledges OpenAI for providing
complimentary access to ChatGPT through the ChatGPT for Academic Researchers program}

\maketitle

\begin{abstract} We prove Littlestone dimension (i.e. the Shelah 2-rank) is bounded polynomially by  threshold dimension (i.e. the maximum length of an order property). Specifically, if a bipartite graph $G$ has threshold dimension less than $k$, then its Littlestone dimension is at most $O(k^6)$.   Put another way, if $G$ is $k$-stable then the Shelah 2-rank is at most $O(k^6)$.  This improves on the previously known bound of $O(2^k)$, published by Hodges in 1981.   
\end{abstract}

\section{Introduction}

This paper considers two measures of combinatorial complexity for bipartite graphs.   The first measures the length of linear orders which can be encoded in a bipartite graph, and is defined in terms of \emph{threshold dimension} in learning theory, in terms of \emph{the order property} in model theory, and in terms of \emph{half-graphs} in combinatorics (Definition \ref{def:nladder}).  The second measures the height of full binary trees which can be encoded in a bipartite graph, and is called \emph{Littlestone dimension} in learning theory, and the \emph{Shelah 2-rank} in model theory (Definition \ref{def:dtree}).  

The existence of a bound on the 2-rank in terms of the maximal length of an order property is a foundational result in model theoretic stability theory,  first proved by Shelah in the 1971 via a compactness argument \cite{Sh71}.   A finitary proof was later published in 1981 by Hodges \cite{Hodges}, who showed the 2-rank is at most $2^{k+2}-3$, where $k$ is the maximal length of an order property.  Hodges' argument remained the only known finitary proof of this result until the present day, although Alon, Livni, Malliaris, and Moran \cite{ALMM} were able to improve the bound to $2^{k+1}-2$ by refining Hodges' method. It was asked by Malliaris and Moran in \cite{MM} whether the form of this bound can be improved, a question also asked by the author many times over the years.  Our goal in this paper is to present a new finitary proof, first generated by ChatGPT Astra 6.2, which produces a bound of the form $O(k^6)$.

\begin{theorem}[Main Theorem]\label{thm:main}
Suppose $G$ is a bipartite graph with threshold dimension less than $k$. Then $G$ has Littlestone dimension at most $O(k^6)$.   In other words, if the edge relation in $G$ is $k$-stable, then its Shelah 2-rank  is at most $O(k^6)$.  
\end{theorem}

The proof of Theorem \ref{thm:main} is an adaptation of an argument used by Malliaris and Shelah to prove the Erd\H{o}s-Hajnal conjecture for stable hypergraphs  \cite[Theorem 3.5]{MS}. Related arguments have subsequently appeared in several papers touching on Littlestone dimension   \cite{MT,CF,Guingona,Walker, PST,KRS}. The important adjustments we make to this strategy are roughly the following.
\begin{itemize}
\item Our main lemma (Lemma \ref{lem:main2}) allows us to bound the number of recursions by the maximal length of an order property (threshold dimension), rather than the 2-rank (Littlestone dimension).   Said lemma is proved via a gluing result for half-graphs (Lemma \ref{lem:split}) and a method for building long  half-graphs from Shelah's reproof of the Erd\H{o}s-Makkai theorem \cite{Sh,EM}.
\item Cardinalities of sets appearing in the sums from \cite{MS} are replaced with a weight function related to one used by Daniely and Halbertal in \cite{DH}.
\end{itemize}

Theorem \ref{thm:main}  reproves an important implication from the Unstable Formula Theorem, a foundational result in model theory (see \cite{Sh71}).  Having a second finitary proof of this is of inherent value.  Theorem \ref{thm:main} also has some combinatorial applications  which we explain below.  

In many interactions between model theory and combinatorics, the more useful formulation of stability is  in terms of the 2-rank (Littlestone dimension), and for this reason,  the 2-rank shows up in the bounds of many such theorems.  For example, Malliaris' and Shelah's regularity lemma for stable graphs says that any sufficiently large $k$-stable graph $G$ admits an $\e$-regular partition with no irregular pairs, and at most $O_d(\e^{-2(d+1)})$ many parts, where $d$ is the 2-rank of the edge relation.  By plugging in Hodges' bound on $d$ in terms of $k$, one obtains a bound of the form $O_k(\e^{-2^{k+2}})$ on the number of parts.  On the other hand, the VC-dimension of such a graph is bounded by $k$, so by a result of \cite{FPS} (which improves the bounds from \cite{AFN,LS}), $G$ also admits a regular partition with at most $O_k(\e^{-6k-3})$ parts, potentially with irregular pairs.  This begged the question of whether one can obtain a regular partition of $G$ which is simultaneously bounded in size by $\e^{-\poly(k)}$, and  also has no irregular pairs.  An affirmative answer to this question is immediately obtained from plugging Theorem \ref{thm:main} into the Malliaris and Shelah  result.  

\begin{corollary}
Suppose $G=(V,E)$ is a sufficiently large $k$-stable graph and $0<\e<1$.  Then there is an $\e$-regular partition of $G$ with no irregular pairs and at most $\e^{-O(k^6)}$ many parts.
\end{corollary}

Finally, a very recent result of Hatami and Lalov improved the known quantitative relationship between Littlestone dimension $d$ and its dual $d^*$, by showing $d^*\leq 2^{O(d)}$ \cite{HL}.  Theorem \ref{thm:main} can be used to give another quick proof of an exponential upper bound of a similar form, albeit with a worse constant.  

\vspace{2mm}

\noindent {\bf Remarks on the bounds:} The author's goal in this preprint is to present the easiest proof, from the standpoint of model theory, that the Shelah 2-rank can be bounded polynomially in terms of the maximal length of an order property.  We have prioritized these concerns over  optimizing the degree of the polynomial. By taking more care with the Ramsey theoretic steps in the argument presented here, one can obtain an improvement to $O(k^3\log k)$.    After preparing the first version of this paper, the author obtained a  different proof from ChatGPT which gives a bound of the form $O(k\log^2 k)$.  This second argument draws more on recent literature on Littlestone dimension in learning theory (namely \cite{filmus, ALMM}).  The  author is currently preparing a human version of the second proof, and has in the meantime posted an AI generated account to her webpage (see \cite{TerryProofs}).  The same note includes a simple example from \cite{MaassTuran} showing the bound cannot be improved beyond k. This leaves the possibilities for the best possible upper bound somewhere between $k$ and $O(k \log^2 k)$.  The author would be very happy to hear if anyone can close this gap.

\subsection{Acknowledgements and AI usage} The author asked ChatGPT 5.5, 5.6 and 6 to improve Hodges' upper bound with no success. An outline of the proof presented here was finally obtained from ChatGPT Astra 6.2.  The author has completely rewritten this proof from scratch and tied its ideas to the literature.   ChatGPT was used for proofreading, for literature review, and formatting of bibliographic entries. All text outside the bibliography was written directly by the author.   

While the main proof in this paper was AI generated, the author's understanding of said proof relies on techniques learned from Maryanthe Malliaris, who several years ago taught the author both the recursing sums argument from \cite{MS} (adapted in our joint paper \cite{MT}), as well as Shelah's proof of the Erd\H{o}s-Makkai Theorem.  As a result, the author was able to recognize these ingredients, and contextualize those portions of the proof.   The insertion of the weight function into the Malliaris-Shelah sums argument appears a new innovation to the author. Upon request from the author, ChatGPT found similar weight functions existed previously used in the literature, specifically in a paper of Daniely and Halbertal \cite{DH}.

\section{Preliminaries}

This section covers necessary notation and conventions. We have organized it into subsections to aid the reader.

\subsection{General notation and conventions} All sets in this paper are from here on assumed to be finite.  Given an integer $n\geq 1$, we let $[n]=\{1,\ldots, n\}$.  We mainly adhere to the following conventions with regards to tuples and singletons.  We will generally put bars over tuples, and no bars over singletons.  If $I\subseteq \mathbb{N}$ and $\xbar=(x_i)_{i\in I}$ is a tuple indexed by $I$ in increasing order, then for any $J\subseteq I$, we let $\xbar_J=(x_{i_1},\ldots, x_{i_t})$ where $\{i_1,\ldots, i_t\}$ is an increasing enumeration of $J$.  For a tuple $\xbar\in X^n$, $x_i$ means the $i$-th element of $\xbar$. We follow the model theoretic convention of conflating tuples with their underlying sets. For example,  if $\xbar=(x_1,\ldots, x_n)$ and $Y$ is a set, we write $\xbar\subseteq Y$ to mean $\{x_1,\ldots, x_n\}\subseteq Y$.  Similarly, we write $y\in \xbar$ to mean $y\in \{x_1,\ldots, x_n\}$.  

We next make precise our notation for dealing with binary strings, which will be needed to define Littlestone dimension/Shelah 2-rank.  By convention, for any set $X$, $X^0=\{\emptyset\}$. 

\begin{notation}[binary strings]\label{not:trees}
Given an integer $d\geq 1$, we let $2^d=\{0,1\}^d$, and by convention, we set $2^0=\{\emptyset\}$.  We then write 
$$
2^{<d}=\bigcup_{i=0}^{d-1}2^i\text{ and }2^{\leq d}=\bigcup_{i=0}^{d}2^i.
$$
We refer to the elements of $2^{\leq d}$ as \emph{binary strings}.  

Given $\sigma,\tau\in 2^{\leq d}$, write $\sigma\triangleleft \tau$ if $\sigma$ is a strict initial segment of $\tau$, and $\sigma\trianglelefteq \tau$ if either $\sigma\triangleleft \tau$ or $\sigma=\tau$.  We write $\sigma(i)$ to denote the $i$-th element in the sequence $\sigma$, and $|\sigma|$ to denote its length. For binary strings $\mu,\sigma$, we write $\sigma\wedge \mu$ to denote the element of $2^{|\sigma|+|\mu|}$ obtained by adjoining $\mu$ onto the end of $\sigma$.  If $0\leq i<j$ and $\sigma\in 2^j$, we let $\sigma|_i$ be the unique element of $2^i$ satisfying $\sigma|_i\triangleleft \sigma$.
\end{notation}

\begin{definition}
Given an integer $d\geq 0$, we refer to $2^{\leq d}$ is a \emph{binary tree}.  We say $\sigma\in 2^{\leq d}$ is a \emph{leaf} if $\sigma\in 2^d$ and an \emph{internal node} if $\sigma\in 2^{<d}$.
\end{definition}

\subsection{Bipartite graphs} We will present our results in terms of bipartite graphs, as both the concept classes of learning theory and the bipartitioned first-order formulas of model theory fit easily into this context.  For us, a \emph{bipartite graph} is a tuple $(U,V; E)$ where $E\subseteq U\times V$. We call $U,V$ the \emph{vertex sets} and $E$ the \emph{edge set}.  Given $U'\subseteq U$ and $V'\subseteq V$, the \emph{induced subgraph of $G$ on $U',V'$} is the bipartite graph $G[U',V']:=(U',V'; E\cap (U'\times V'))$.  We will use the following notation.

\begin{definition}[Graph notation]
Let  $G=(U,V; E)$ be a bipartite graph. 
\begin{enumerate}
\item Define $E^1=E$ and $\neg E=E^0=(U\times V)\setminus E$.
\item For each $u\in U$, define 
\begin{align*}
N_G(u)&=N_G^1(u)=\{v\in V: (u,v)\in E\}\text{ and }\\
\neg N_G(u)&=N_G^0(u)=\{v\in V: (u,v)\in E^0\}.
\end{align*}
\item For $v\in V$, define $N_G(v)=N_G^1(v)$ and $\neg N_G(v)=N^0_G(v)$ analogously.  
 
\end{enumerate}
\end{definition}

We will at times have occasion to discuss generalizations of bipartite graphs with several disjoint edge relations. In particular, an \emph{edge-colored bipartite graph} is a tuple of the form $(U,V; E_1,\ldots, E_s)$, where $s\geq 1$ and $E_1,\ldots, E_s$ are pairwise disjoint subsets of $U\times V$.  Note that bipartite graphs are special cases of edge-colored bipartite graphs.

\subsection{Trees and ladders}

As a result of their wide interest, the topics of study in this paper go by several names in the literature. Here we will roughly follow terminology from Hodges' paper \cite{Hodges}, and state our results in terms of trees and ladders. We begin by defining ladders. 

\begin{definition}[Ladders]\label{def:nladder}
Given a bipartite graph $G=(U,V;E)$, an \emph{$n$-ladder in $G$} consists of a pair  $(\abar;\bbar)$ where $\abar=(a_1,\ldots, a_n)\in U^n$,  $\bbar= (b_1,\ldots, b_n)\in V^n$, and such that the following holds.
\begin{align*}
&\text{ For all $1\leq i,j\leq n$, $(a_i,b_j)\in E$ if and only if $i\leq j$.   }
\end{align*}
\end{definition}

In model theory, ladders are also called \emph{order properties}, and in combinatorics, they are called \emph{half-graphs}. We next define the ladder rank.

\begin{definition}[Ladder rank]
Suppose $G=(U,V;E)$ is a bipartite graph.
\begin{enumerate}
\item Given $B\subseteq V$, the \emph{ladder rank of $B$ in $G$}, denoted $\ell(B)$, is defined to be 
$$
\ell(B):=\max\left( \{0\}\cup \{n\geq 1: \text{ there exists an $n$-ladder $(\abar;\bbar)$ in $G$ with $\bbar\subseteq B$}\}\right).
$$
\item The \emph{ladder rank of $G$}, denoted $\ell(G)$, is the ladder rank of $V$ in $G$.
\end{enumerate}

\end{definition}

In learning theory, ladder rank corresponds to \emph{threshold dimension}. This type of ladder rank has been central in several of the authors' previous papers, including \cite{TWtriads, TWfinite, TWabelian, TWhigher}.  In model theory, graphs with ladder rank less than $k$ are called \emph{$k$-stable}.  We now turn to defining the trees of interest (see also Notation \ref{not:trees}).

\begin{definition}[Trees]\label{def:dtree}
Given a bipartite graph $G=(U,V;E)$, a \emph{$d$-tree in $G$} consists of a pair $(\abar;\bbar)$ with  $\abar=(a_{\sigma})_{\sigma\in 2^{<d}}\in U^{2^d-1}$ and $\bbar=(b_{\eta})_{\eta \in 2^d}\in V^{2^d}$ such that 
\begin{align}\label{al:treedef}
\text{ for all $\sigma\in 2^{<d}$ and $\eta\in 2^d$ satisfying $\sigma\triangleleft \eta$,   $(a_\sigma,b_\eta)\in E$ if and only if $\sigma\wedge 1\trianglelefteq \eta$.  }
\end{align}
\end{definition}

Given a $d$-tree as in Definition \ref{def:dtree}, we refer to the vertices $a_{\sigma}$ as \emph{internal nodes} and the vertices $b_{\eta}$ as \emph{leaves}. This comes with an associated rank.

\begin{definition}[Tree rank]
Suppose $G=(U,V;E)$ is a bipartite graph.
\begin{enumerate}
\item Given $B\subseteq V$, the \emph{tree rank of $B$ in $G$}, denoted $t(B)$, is defined to be 
$$
t(B):=\max\left( \{0\}\cup \{d\geq 1: \text{ there exists an $d$-tree $(\abar;\bbar)$ in $G$ with $\bbar\subseteq B$}\}\right).
$$
\item The \emph{tree rank of $G$}, denoted $t(G)$, is the tree rank of $V$ in $G$.
\end{enumerate} 
\end{definition}

In the language of learning theory, tree rank corresponds to \emph{Littlestone dimension}, while in model theory, this is called \emph{Shelah 2-rank}. We will also use the following version of ladder rank localized to subsets.

We now observe that the roles of $E$ and $\neg E$ in the definition of an $n$-ladder (Definition \ref{def:nladder}) are not symmetric. For example, any $n$-ladder is guaranteed to have one vertex, $a_1$, connected to all the $b_i$, whereas there is no vertex $a_i$ which is \emph{non-connected} to all of  the $b_i$. It will be convenient for us to work with an (essentially equivalent) version of $n$-ladders in which  the behavior of $E$ and $\neg E$ is symmetric.

\begin{definition}[Symmetric ladders]
Suppose $G=(U,V;E)$ is a bipartite graph.
\begin{enumerate}
\item  A \emph{symmetric $n$-ladder in $G$} consists of a sequence $(\abar;\bbar)$ where $\abar=(a_1,\ldots, a_n)\in U^{n}$ and $\bbar= (b_0,\ldots, b_n)\in V^{n+1}$ satisfy 
\begin{align*}
&\text{ for all $1\leq i\leq n$ and $0\leq j\leq n$, $(a_i,b_j)\in E$ if and only if $i\leq j$.   }
\end{align*}
\item Given a set $B\subseteq V$, the \emph{symmetric ladder rank of $B$ in $G$}, denoted $\ell_0(B)$, is defined to be 
$$
\max\left( \{0\}\cup \{n\geq 1: \text{there exists a symmetric $n$-ladder $(\abar;\bbar)$ in $G$ with $\bbar\subseteq B$}\}\right).
$$
\end{enumerate}
\end{definition}

Any symmetric $n$-ladder obviously contains an $n$-ladder (simply delete $b_0$).  On the other hand, it is easy to find a symmetric $n$-ladder in any $(n+1)$-ladder (one simply deletes $a_1$).

\begin{fact}\label{fact:symladder}
If $G=(U,V; E)$ contains an $(n+1)$-ladder, then $G$ also contains a symmetric $n$-ladder. On the other hand, if $G$ contains a symmetric $n$-ladder, then $G$ contains an $n$-ladder.
\end{fact}

\subsection{A little model theory}

We will use simplified versions of model theoretic types and indiscernible sequences.  

\begin{definition}
Suppose $G=(U,V; E_1,\ldots, E_s)$ is an edge-colored bipartite graph, $m\geq 0$ and $n\geq 1$ are integers, $\cbar,\dbar\in U^m$, and $\abar,\bbar\in V^n$. 
\begin{enumerate}
\item We say $\abar$ and $\bbar$ \emph{have the same quantifier free type over $\cbar$},  if for all $1\leq j\leq n$, all $c\in \cbar$, and all $\alpha\in [s]$, $(c,a_j)\in E_{\alpha}$ if and only if $(c,b_j)\in E_{\alpha}$. In this case we write 
$$
\qf(\abar/\cbar)=\qf(\bbar/\cbar) \text{ or  }\abar\equiv_{\cbar}\bbar.
$$
When $\cbar=\emptyset$, we simply write $\qf(\abar)=\qf(\bbar) \text{ or   }\abar\equiv\bbar$.
\item We say $\cbar$ and $\dbar$ \emph{have the same quantifier free type over $\abar$},  if for all $1\leq j\leq m$, all $a\in \abar$, and all $\alpha\in [s]$, $(c_j,a)\in E_{\alpha}$ if and only if $(d_j,a)\in E_{\alpha}$. In this case we write 
$$
\qf(\cbar/\abar)=\qf(\dbar/\abar) \text{ or  }\cbar\equiv_{\abar}\dbar.
$$
When $\abar=\emptyset$, we simply write $\qf(\cbar)=\qf(\dbar) \text{ or   }\cbar\equiv\dbar$.
\item We say a tuple $\abar\in V^n$ is \emph{indiscernible over $\cbar$} if for all $1\leq i,j\leq n$, $a_i\equiv_{\cbar}a_j$. 
\item We say a tuple $\ubar\in U^m$ is \emph{indiscernible over $\bbar$} if for all $1\leq i,j\leq m$, $u_i\equiv_{\bbar}u_j$
\end{enumerate}
\end{definition}

We next state a standard Ramsey theoretic lemma for edge-colored bipartite graphs. This lemma has appeared throughout  model theory and graph theory.  Indeed, it is a very special case of the existence of indiscernible sequences, a fundamental tool in model theory.   We sketch a quick proof for the convenience of the reader based on \cite[Proposition A.2]{CT}.  Below we let $R_t(m)$ denote the $t$-color Ramsey number, i.e. the smallest integer $n$ so that any $t$-coloring of the edges in $K_n$ induces a monochromatic clique on $m$ vertices.  The argument of Erd\H{o}s and Szekeres shows that for any $t\geq 2$,  $R_t(m)\leq t^{tm}$ \cite{ES}.  

\begin{lemma}\label{lem:ind}
Suppose $s,t\geq 2$ and $k\geq 1$ are integers, $G=(U,V; E_1,\ldots, E_s,R_1,\ldots, R_t)$ is a bipartite edge colored graph, and $c_1,\ldots, c_T\in U$ and $a_1,\ldots,a_T\in V$ are such that the following holds.
$$
\text{$1\leq i< j\leq T$ implies $c_ia_j\in E_1\cup \ldots \cup E_s$ and $c_ja_i\in R_1\cup \ldots \cup R_t$.}
$$ 
If $T\geq  (st)^{stk}$,  then there is a subsequence $i_1<\ldots<i_k$,  $\alpha \in [s]$, and $\gamma\in [t]$ such that 
\begin{align*}
&1\leq u<v\leq k\Rightarrow c_{i_u}a_{i_v}\in E_{\alpha}\text{ and }\\ 
&1\leq v<u\leq k\Rightarrow c_{i_u}a_{i_v}\in R_{\gamma}\\
\end{align*} 
\end{lemma}
\begin{proof}
Create an $st$-coloring of $K_T$ as follows. Given $i<j$ and $i'<j'$, we let $\{i,j\}$ and $\{i',j'\}$ have the same color if and only if $c_ia_j\equiv c_{i'}a_{j'}$ and $c_ja_i\equiv c_{j'}a_{i'}$.   This clearly requires at most $st$ colors.  Since $T\geq R_{st}(k)$, there is a monochromatic clique on at least $k$ vertices, say $i_1<\ldots<i_k$.  Then by construction there exists $\alpha\in [s]$ and $\gamma\in [t]$ such that $1\leq u< v\leq k\Rightarrow c_{i_u}a_{i_v}\in E_{\alpha}$ and $1\leq v<u\leq k\Rightarrow c_{i_u}a_{i_v}\in R_{\gamma}$.
\end{proof}

\subsection{VC-dimension}
Here we state a few definitions and facts related to VC-dimension.  We first define VC-dimension for bipartite graphs. We note to the reader that, and in the definitions of tree and ladder ranks, the roles of $U$ and $V$ in the are not symmetric in our definition of VC-dimension.  

\begin{definition}
Suppose $G=(U,V;E)$ is a bipartite graph.  
\begin{enumerate}
\item Given $U'\subseteq U$, define $\pi_G(U')=|\{N_G(x)\cap U': x\in V\}|$. 
\item We say $U'\subseteq U$ is \emph{shattered in $G$} if $\pi_G(U')=2^{|U'|}$.  Note the emptyset is always shattered in $G$. 
\item The \emph{VC-dimension of $G$} is 
$$
\VC(G):=\max\{|U'|: U'\subseteq U\text{ is shattered in }G\}.
$$ 
\item More generally, given $B\subseteq V$, 
$$
\VC(G|B)=\max \{|U'|: U'\subseteq U\text{ is shattered in }G[U,B]\},
$$
where we recall $G[U,B]$ denotes the induced subgraph of $G$ with vertex sets $U,B$.
\end{enumerate}
\end{definition}

We next state the Sauer-Shelah Lemma (see \cite{S, Sh}). 

\begin{theorem}[Sauer-Shelah Lemma]\label{thm:ss}
Suppose $G=(U,V; E)$ is a bipartite graph with $\VC(G)\leq d$. Then for all $U'\subseteq U$,
$$
\pi_G(U')\leq \sum_{j=0}^d {|U'|\choose j}.
$$
\end{theorem}

Finally we will use the following simple observations.

\begin{fact}\label{fact:mon}
Suppose $G=(U,V;E)$ is a bipartite graph.   If $B'\subseteq B\subseteq V$, then $\ell(B')\leq \ell(B)$, $\ell_0(B')\leq \ell_0(B)$, $VC(G|B)\leq \ell_0(B)$, and $\VC(G|B')\leq \VC(G|B)$. 
\end{fact}

\section{Reduction to the main lemma}

In this section we will prove Theorem \ref{thm:main} modulo our main lemma, Lemma \ref{lem:main2}.  Lemma \ref{lem:main2} shows the ladder rank behaves a bit like the usual Shelah 2-rank, and will be proved in the next section.  Before stating it, we give a bit of motivation.

As outlined in the introduction, the overall plan for Theorem \ref{thm:main} is to perform an adaptation of the argument used by Malliaris and Shelah to prove the Erd\H{o}s-Hajnal conjecture for stable hypergraphs in \cite{MS}.  The argument from \cite{MS} involves successively partitioning the vertex set using neighborhoods of vertices, then observing certain recursive relationships among sums involving cardinalities of sets appearing in the partitions.   Like many arguments in stability theory, said argument relies crucially on the following fact:
\begin{align}\label{al:trdrop}
&\text{For any $d\geq 1$, any bipartite graph $G=(U,V; E)$ with tree rank at most $d$,}\\
\nonumber&\text{ and any $x\in U$, either $N_G(x)$ or $\neg N_G(x)$ must have tree rank at most $d-1$ in $G$.  }
\end{align}
The na\"{i}ve analogue of (\ref{al:trdrop}) with tree rank replaced by ladder rank is easily seen to be false. However, we will show in Lemma \ref{lem:main2} below that a weaker analogue does hold.  Specifically, we prove that if $G=(U,V; E)$ has symmetric ladder rank at most $k$, then for any vertex $x\in U$, one of $N_G(x)$ or $\neg N_G(x)$ must admit a partition into boundedly many sets, each of symmetric ladder rank at most $k-1$. 

\begin{lemma}[Main lemma]\label{lem:main2}
Suppose $G=(U,V;E)$ is a bipartite graph, $k>0$ is an integer, and $B\subseteq V$ is a nonempty set satisfying $\ell_0(B)=k$.  Then for all $x\in U$, there is $\alpha\in \{0,1\}$ and a partition $\calP$ of $N_G^{\alpha}(x)\cap B$ with $|\calP|\leq (160k)^{80 k^4}$ such that every $P\in \calP$ has  $\ell_{0}(P)< k$. 
\end{lemma}

Lemma \ref{lem:main2} is proved in Section \ref{sec:mainlemma}.  We now prove the main theorem assuming Lemma \ref{lem:main2}, adapting the recursing sums argument of \cite{MS}. A more concrete overview of these adaptations is as follows: 
\begin{itemize}
\item we use symmetric ladder rank and Lemma \ref{lem:main2} in place of tree rank and (\ref{al:trdrop}).
\item we replace cardinalities in the sums with a weight function that takes into account the ladder rank as well as branching created in Lemma \ref{lem:main2}. A similar weight function has appeared before in the literature, namely in \cite{DH}.  
\item the preceding bullets and Lemma \ref{lem:main2} always allow  us to bound the recursion using ladder rank in place of tree rank
\end{itemize}

\vspace{2mm}

\noindent{\bf Proof of Theorem \ref{thm:main}.} Let $k\geq 0$ be an integer, fix a bipartite graph $G=(U,V;E)$ with $\ell(G)=k$, and let $d=t(G)$. If $k=0$, it is not difficult to see from the definitions that $t(G)=0$ also holds, so in this case we are done.  

Assume now $k>0$.  Note $\VC(G)\leq k$ by Fact \ref{fact:mon}. Setting $Q=(160k)^{80 k^4}$, we see that Lemma \ref{lem:main2} implies that for any vertex $x\in U$, one of $N_G(x)$ or $\neg N_G(x)$ admits a partition into at most $Q$ parts, each of symmetric ladder rank at most $k-1$.  An important quantity in our proof will be the following parameter assigned to subsets of $V$. Specifically, given a subset $R\subseteq V$, define its \emph{weight} to be 
$$
w(R):=(2Q)^{\ell_0(R)}.
$$   
Since $t(G)=d$, there exist vertices $(a_{\sigma})_{\sigma\in 2^{<d}}\subseteq U$ and $(b_{\eta})_{\eta\in 2^d}\subseteq V$ such that (\ref{al:treedef}) holds as in Definition \ref{def:dtree}.  The internal nodes in the tree naturally give rise to partitions of $V$ as follows.  Set $B_{\emptyset}=V$, and for each $\sigma\in 2^{< d}$ with $|\sigma|\geq 1$, set $B_{\sigma}=\bigcap_{i=1}^{|\sigma|}N_G^{\sigma(i)}(a_{\sigma|_{i-1}})$.  For each $i\in \{0,\ldots, d\}$, setting $\calB_i=\{B_{\sigma}: \sigma\in 2^i\}$ we obtain a sequence of refining partitions $\calB_d\preceq \ldots\preceq \calB_0$ of $V$.

We next define by induction a sequence of partitions $\calP_0,\ldots, \calP_d$ of $V$ such that the following hold. 
\begin{enumerate}[(I)]
\item For each $1\leq i\leq d$, $\calP_{i}\preceq \calP_{i-1}$,
\item For each $0\leq i\leq d$, $\calP_i\preceq\calB_i$,
\item For each $1\leq i\leq d$ and $P\in \calP_{i-1}$, $\sum_{R\in \calP_{i}: R\subseteq P}w(R)\leq \frac{3}{2}w(P)$. 
\end{enumerate}

\noindent{\bf Base Case:} Let $\calP_{0}=\{V\}$.  Then it is easy to see (I)-(III) hold for $i=0$. Indeed, (I) and (III) hold  vacuously for $i=0$, and (II) holds since $\calP_0=\calB_0$.   

\vspace{2mm}

\noindent{\bf Step $i+1$:} Suppose $0\leq i<d$, and assume by induction we have chosen $\calP_i$   such that (I)-(III) hold for $i$.  For each $P\in \calP_i$, define a partition $\calR(P)$ of $P$ as follows.

\noindent{\bf Case 1:} Suppose first $\ell_0(P)=0$. Then set $\calR(P)=\{P\}$, and note that $w(P)=(2Q)^0=1$, so $\sum_{R\in \calR(P)}w(R)=w(P)\leq \frac{3}{2}w(P)$.

\noindent{\bf Case 2:} Suppose now $\ell_0(P)>0$.  By our induction hypothesis, $\calP_i$ refines $\calB_i$, so there is some $\sigma\in 2^i$ such that $P\subseteq B_{\sigma}$.  Define
$$
P_1=N_G(a_{\sigma})\cap P\subseteq B_{\sigma\wedge 1}\text{ and }P_0=\neg N_G(a_{\sigma})\cap P\subseteq B_{\sigma\wedge 0}.
$$
 By Lemma \ref{lem:main2} and our choice of $Q$, there is $\alpha\in \{0,1\}$ and a partition $\calR(P_{\alpha})$ of $P_{\alpha}$ of size at most $Q$, such that each $R\in \calR(P_{\alpha})$ satisfies $\ell_0(R)<\ell_0(P)$.  Let $\calR(P_{1-\alpha})=\{P_{1-\alpha}\}$ if $P_{1-\alpha}\neq \emptyset$, and otherwise let $\calR(P_{1-\alpha})=\emptyset$. We now set $\calR(P)=\calR(P_{\alpha})\cup \calR(P_{1-\alpha})$, and note that,  by construction, $\calR(P)$ is a partition of $P$ refining $\{P\cap B_{\sigma\wedge 1}, P\cap B_{\sigma\wedge 0}\}$. Moreover,
\begin{align*}
\sum_{R\in \calR(P)}w(R)\leq |\calR(P_{\alpha})|(2Q)^{\ell_0(P)-1}+|\calR(P_{1-\alpha})|(2Q)^{\ell_0(P)}&\leq Q(2Q)^{\ell_0(P)-1}+(2Q)^{\ell_0(P)}\\
&=\frac{3}{2}w(P),
\end{align*}
where the first inequality uses the definition of $\calR(P)$ and Fact \ref{fact:mon}.  We have now defined a partition $\calR(P)$ for each $P\in \calP_i$.  We obtain the $(i+1)$-st partition of $V$ by setting $\calP_{i+1}=\bigcup_{P\in \calP_i}\calR(P)$. It is not difficult to check that, by construction, (I)-(III) hold for $i+1$. This ends the construction.

We have now built our sequence of partitions $\calP_d\preceq \cdots \preceq\calP_0$ satisfying (I)-(III).  For each $0\leq i\leq d$, set $W_i=\sum_{R\in \calP_i}w(R)$.  Observe that, using properties (I) and (III) of the construction, we have that for all $0\leq i\leq d-1$,
\begin{align*}
W_{i+1}=\sum_{P\in \calP_i}\sum_{R\in \calP_{i+1}: R\subseteq P}w(R)\leq \sum_{P\in \calP_i}\frac{3}{2}w(P)=\frac{3}{2}W_i. 
\end{align*}
From this we can conclude that 
\begin{align}\label{al:w0}
W_0\geq (2/3)W_1\geq \ldots \geq (2/3)^dW_d.
\end{align}
  By property (II),  $\calP_d$ refines $\calB_d$. Since $|\calB_d|\leq 2^d$ holds by definition, this implies Thus $|\calP_d|\geq 2^d$.  By definition of weight, $w(R)\geq 1$ for any $R\subseteq V$. Consequently, 
\begin{align}\label{al:wd}
W_d=\sum_{P\in \calP_d}w(P)\geq |\calP_d|\geq 2^d.
\end{align}
Since $k=\ell(G)$, and by definition of $\calP_0$, we also have $W_0=(2Q)^{\ell_0(V)}\leq (2Q)^k$. Combining this with (\ref{al:w0}) and (\ref{al:wd}) yields  
$$
(2Q)^k\geq W_0\geq (2/3)^d W_d\geq (2/3)^d 2^d=(4/3)^d.
$$
Rearranging, we obtain 
$$
d\leq \frac{k\log (2Q)}{\log (4/3)}\leq O(k^6),
$$
where the last inequality is by definition of $Q$.
\qed

\vspace{2mm} 

\noindent{\bf Further remarks on bounds:} The reader may notice that if the bound in Lemma \ref{lem:main2} could be made polynomial in $k$ rather than exponential, then the above proof would give a bound of the form $O(k\log k)$.  However, ChatGPT produced for the author an example showing that Lemma \ref{lem:main2} requires at least exponential bounds.  With exponential bounds in Lemma \ref{lem:main2} (i.e. with $Q=2^{O(k)}$) the above argument is at best able to produce a bound of the form $O(k^2)$, which falls short of the second AI-proof currently under preparation by the author \cite{TerryProofs}.  In light of this, the author has decided the lower bound example for Lemma \ref{lem:main2} was rather complicated  is outside the scope of this paper.   

\section{Main lemma: lowering ladder rank}\label{sec:mainlemma}

The purpose of this section is to prove Lemma \ref{lem:main2}.  We do this by proving a slightly more general statement (Lemma \ref{lem:main}) which roughly says that one cannot have too many short ladders lying around inside both $N_G(x)$ and $\neg N_G(x)$ without creating a single ladder of longer length.  

\begin{lemma}\label{lem:main}
Suppose $G=(U,V;E)$ is a bipartite graph, $k>0$ and $d\geq 0$ are integers, and $B\subseteq V$ is a nonempty set satisfying $\VC_G(G|B)\leq d$.   Assume $x\in U$ satisfies the following, where $M=4k^2(2k+6)$ and $T=M(4k^2)^M$.
\begin{align}\label{al:hyp}
&\text{ for any $\alpha\in \{0,1\}$, and any partition $\calP$ of $N_G^{\alpha}(x)\cap B$ with $|\calP|\leq (1+kT)^d$,}\\
\nonumber&\text{ there is some $P\in \calP$ with $\ell_0(P)\geq k$. }
\end{align}
Then $\ell_0(B)>k$. 
\end{lemma}

Before proving Lemma \ref{lem:main}, we give an informal discussion of the  ideas in the proof and their context from the literature.  From the authors perspective, the closest analogue  in the literature is a reproof by Shelah of the Erd\H{o}s-Makkai Theorem, which shows the existence of uncountably many $\varphi$-types over a countable set implies the existence of an infinite order property (see (B) and (C) in the proof of Theorem 1.2 and Theorem 1.4 in \cite{Sh}).  Shelah's proof proceeds roughly as follows.

\vspace{2mm}

\noindent{\bf Step 1:} Inductively build an infinite sequence of triples $(u_i,c^1_i,c^2_i)_{i\in \omega}$ exhibiting the following.
\begin{enumerate}[(i)]
\item indiscsernibility in one direction:  $i<j\Rightarrow c^1_j\equiv_{u_i}c^2_j$,
\item splitting in the other direction:  $j<i \Rightarrow c^1_j\not\equiv_{u_i}c^2_j$. 
\end{enumerate}

\noindent{\bf Step 2:} Extract a long order property from the configuration in Step 1.

\vspace{2mm}

Let us first discuss Step 1. In Shelah's paper, the splitting in (ii) is obtained from the assumption of many types.  In our case, we will create splitting using the condition (\ref{al:hyp}) appearing in the statement of Lemma \ref{lem:main}, which one can think of as saying there is an abundance of ladders in both the neighborhood and non-neighborhood of a vertex $x$.  On the other hand, we must obtain the necessary indiscernibility in (i) without blowing up the bounds too much, and for this reason we assume bounded VC-dimension. In the infinitary proof, this is not an issue as one can simply use a pigeonhole argument without worrying about bounds.    

Our finitary analogue of Step 2 is quite straightforward, so we will simply prove this below.   It is slightly more complicated than Step 2 above, but reflects what is needed in our proof. The Ramsey theoretic content is essentially the same.

\begin{lemma}[Ladder extraction]\label{lem:extract}
Suppose $G=(U,V; E)$ is a bipartite graph, $k\geq 1$ and $m\geq (4k^2)^{8k^2(k+3)}$ are integers, and $\ubar_1,\ldots,\ubar_m\in U^{k}$,  $\cbar_1,\ldots, \cbar_m\in V^{k+1}$ are such that  the following hold.
\begin{enumerate}
\item (indiscernibility in one direction) for all $1\leq i<j\leq m$, $\cbar_j$ is indiscernible over $\ubar_i$.
\item (splitting in the other direction) for all $1\leq i<j\leq m$, there are $0\leq t_{ij}<k$ and $1\leq p_{ij}\leq k$ such that $\qf(c_i^{t_{ij}}/u_j^{p_{ij}})\neq \qf(c_i^{t_{ij}+1}/u_j^{p_{ij}})$.

\end{enumerate}
Then there exists a symmetric $(k+1)$-ladder in $G$.  
\end{lemma}
\begin{proof}
By assumption, for each $1\leq i<j\leq m$, there is $\beta_{ij}\in \{0,1\}$ such that $(u_j^{p_{ij}},c_i^{t_{ij}})\in E^{\beta_{ij}}$ and $(u_j^{p_{ij}},c_i^{t_{ij}+1})\in E^{1-\beta_{ij}}$. Our assumptions also tell us there is some $\alpha_{ij}\in \{0,1\}$ such that $\cbar_j\subseteq N_G^{\alpha_{ij}}(u_i^{p_{ij}})$.

Create an edge colored bipartite graph $H$ with vertex sets $\{\ubar_1,\ldots, \ubar_m\}$ and $\{\cbar_1,\ldots, \cbar_m\}$, and with the following edge colors, for $0\leq t<k$, $1\leq p\leq k$, and $\alpha,\beta\in \{0,1\}$.
\begin{align*}
E_{t,p,\alpha}&=\{\ubar_i\cbar_j: 1\leq i<j\leq m\text{ and }t_{ij}=t,p_{ij}=p, \text{ and }\alpha_{ij}=\alpha\} \text{ and }\\
R_{\beta}&=\{\ubar_i\cbar_j: 1\leq j<i\leq m\text{ and }\beta_{ji}=\beta\}.
\end{align*}
Our assumption implies 
\begin{align*}
 1\leq i<j\leq m \Rightarrow (\ubar_i,\cbar_j)\in \bigcup_{0\leq t<k}\bigcup_{1\leq p\leq k}\bigcup_{\alpha\in \{0,1\}}E_{t,p,\alpha}\text{ while }(\ubar_j,\cbar_i)\in R_0\cup R_1.
\end{align*}
Since $m\geq (4k^2)^{8k^2(k+3)}$, Lemma \ref{lem:ind} applied to $H$ implies there exists an increasing subsequence 
$$
i_1<j_1<\cdots<i_{k+3}<j_{k+3},
$$
 and indices $0\leq t<k$, $1\leq p\leq k$, and $\alpha,\gamma\in \{0,1\}$ such that 
\begin{align*}
&1\leq u\leq v\leq k+3\Rightarrow (\ubar_{i_u},\cbar_{j_v})\in E_{t,p,\alpha}\text{ and }1\leq v<u\leq k+3\Rightarrow (\ubar_{i_u},\cbar_{j_v})\in R_{\gamma}.
\end{align*}
Thus
\begin{align*}
&1\leq u\leq v\leq k+3\Rightarrow (u^p_{i_u},c^t_{j_v})\in E^{\alpha} \text{ and }(u^p_{i_u},c^{t+1}_{j_v})\in E^{\alpha},\text{ while }\\
&1\leq v<u\leq k+3\Rightarrow (u^p_{i_u},c^{t}_{j_v})\in E^{\gamma}\text{ and }(u^p_{i_u},c^{t+1}_{j_v})\in E^{1-\gamma}.
\end{align*}
By relabeling the $c_i^j$ if necessary, let us assume $\gamma=0$.  Now if $\alpha=1$, we have a $(k+3)$-ladder in $G$ given by $(u^p_{i_1},\ldots, u^p_{i_{k+3}}; c_{j_1}^{t},\ldots, c_{j_{k+3}}^{t})$.  If $\alpha=0$, then we have a $(k+2)$-ladder in $G$ given by $(u^p_{i_{k+3}},\ldots, u^p_{i_2}; c_{j_{k+2}}^{t+1},\ldots, c_{j_1}^{t+1})$.  By Fact \ref{fact:symladder}, there must exist some symmetric $k$-ladder in $G$, which completes the proof. 
\end{proof}

With our finite version of Step 2 completed, we return to producing the correct finite analogue of Step 1 from the assumptions in Lemma \ref{lem:main}. This strategy will have two parts. First, the assumptions will tell us that ladders are sufficiently bountiful while the VC-dimension is bounded, allowing us to construct a sequence of ladders satisfying certain indiscernibility properties relative to one another.  We will then apply the following lemma, which says that given two $k$-ladders, one in $N_G(x)$ and one in $\neg N_G(x)$, if they moreover satisfy certain indiscernibility properties, one can either find  splitting, or glue parts of the ladders together to get an even longer ladder.

\begin{lemma}\label{lem:split}
Suppose $G=(U,V;E)$ is a bipartite graph, $B\subseteq V$ is nonempty, and $n\geq 0$ is an integer. Fix $x\in U$, and let $\ubar,\vbar\in U^n$, and $\bbar,\cbar\in B^{n+1}$ satisfy the following.
\begin{enumerate}
\item $(\ubar;\bbar)$ and $(\vbar;\cbar)$ are symmetric $n$-ladders in $G$.
\item   $\cbar\subseteq N_G(x)$ and $\bbar \subseteq \neg N_G(x)$.   
\item $\bbar$ is indiscernible over $\vbar$. 
\end{enumerate}
Then one of the following holds.
\begin{enumerate}[(i)]
\item (long ladder) $\ell_0(B)>n$, or
\item (splitting) there exists $1\leq i\leq n$ such that $N_G(u_i)\cap \cbar$ and $ \cbar\setminus N_G(u_i)$ are both non-empty.
\end{enumerate}
\end{lemma}
\begin{proof}
Let $\alpha:[n]\rightarrow \{0,1\}$ be such that for each $1\leq i\leq n$, $\bbar\subseteq N_G^{\alpha(i)}(v_i)$. Assume (ii) is false. We prove (i) holds.  Since (ii) is false, there is a function $\beta:[n]\rightarrow \{0,1\}$ such that for all $i\in [n]$, $\cbar \subseteq N_G^{\beta(i)}(u_i)$.  For each $\mu\in \{0,1\}$ let
$$
I_{\mu}=\{i\in [n]:  \beta(i)=\mu\}\text{ and }J_{\mu}=\{i\in [n]: \alpha(i)=\mu\}
$$
Now it is an easy exercise to show that the following sequences are both symmetric ladders in $G$:
$$
(\ubar_{I_1}, x, \vbar_{J_0}; b_0,\bbar_{I_1}, c_0,\cbar_{J_0})\text{ and }(\vbar_{J_1}, \ubar_{I_0}; c_0,\cbar_{J_1},\bbar_{I_0}). 
$$
 
These ladders have lengths $|I_1|+|J_0|+1$ and $|I_0|+|J_1|$, respectively, so it suffices to show one of these is strictly larger than $n$.  Indeed, since $|I_1|=n-|I_0|$ and $|J_1|=n-|J_0|$, we have that 
$$
|I_1|+|J_0|+1+|I_0|+|J_1|=2n+1.
$$
Consequently, one of $|I_i|+|J_0|+1$ or $|I_0|+|J_1|$ is strictly larger than $n$, as desired.
\end{proof}

We are now ready to prove  Lemma \ref{lem:main}.  We note that in its statement,  we allow a partition to be the empty partition of the empty set. 

\vspace{2mm}

\noindent{\bf Proof of Lemma \ref{lem:main}.} To ease notation, let $m=2k+6$, $M=4k^2m$, $T=M(4k^2)^M$, and $Q=(1+kT)^d$.  Throughout we write $B_1=N_G(x)\cap B$ and $B_0=B\setminus N_G(x)$.  We will inductively construct a sequence
\begin{align}\label{al:seq}
 (\bbar_1,\ubar_1),(\cbar_1,\vbar_1),\ldots, (\bbar_T,\ubar_T),(\cbar_T,\vbar_T)
\end{align}
such that the following hold.
\begin{enumerate}[(I)]
\item each $(\ubar_i,\bbar_i)$ is a symmetric $k$-ladder in $G$ with $\bbar_i\subseteq B_0$ 
\item each $(\vbar_i,\cbar_i)$ is a symmetric $k$-ladder in $G$ with $\cbar_i\subseteq B_1$ 
\item for each $1\leq i<j\leq T$,  $\cbar_j$ is indiscernible over $\ubar_i$, 
\item for each $1\leq i<j\leq T$,  $\bbar_j$ is indiscernible over $\vbar_i$.
\end{enumerate}

\vspace{2mm}

\underline{Step 1}: Let $\calP_1$ be the trivial partition of $B_0$, and let $(\ubar_1,\bbar_1)$ be a symmetric $k$-ladder with $\bbar_1\subseteq B_0$ (this exists by applying our assumption (\ref{al:hyp}) to $\calP_1$).   Then let $\calQ_1$ be the partition of $B_1$ defined by letting $b,b'$ be in the same part if and only if $b\equiv_{\ubar_1}b'$. By the Sauer-Shelah lemma (Theorem \ref{thm:ss}), 
$$
|\calQ_1|\leq \sum_{j=0}^{d}{|\ubar_1|\choose j}\leq (1+k)^d\leq Q.
$$
Thus, (\ref{al:hyp}) applied to $\calQ_1$ tells us we may choose a symmetric $k$-ladder $(\vbar_1,\cbar_1)$ with $\cbar_1$ contained in a single element of $\calQ_1$.  In other words, $\cbar_1$ is indiscernible over $\ubar_1$.

\underline{Step $i+1$}: Suppose that $1\leq i<T$, and assume by induction we have constructed $(\bbar_1,\ubar_1),(\cbar_1,\vbar_1),\ldots, (\bbar_i,\ubar_i),(\cbar_i,\vbar_i)$.  Let $\calP_{i+1}$ be the partition of $B_0$ defined by letting $b,b'$ be in the same part if and only if $ b\equiv_{\vbar_1,\ldots, \vbar_i}b'$.  By the Sauer-Shelah lemma, 
$$
|\calP_{i+1}|\leq \sum_{j=0}^{d}{|\vbar_1\ldots \vbar_i|\choose j}\leq \sum_{j=0}^{d}{ki\choose j}\leq (1+ki)^d\leq Q,
$$
where the last inequality uses that $i<T$ and $Q=(1+kT)^d$.  Thus, (\ref{al:hyp}) applied to $\calP_{i+1}$ tells us we may choose a symmetric $k$-ladder $(\ubar_{i+1},\bbar_{i+1})$ with $\bbar_{i+1}$ contained in some single part of $\calP_{i+1}$.  In other words, $\bbar_{i+1}$ is indiscernible over $\vbar_1 \ldots \vbar_i$.  
 
 Now let $\calQ_{i+1}$ be the partition of $B_1$ defined by letting $b,b'$ be in the same part if and only if $b\equiv_{\ubar_1\ldots \ubar_i}b'$.  Similar to above, we have by the Sauer-Shelah lemma, 
$$
|\calQ_{i+1}|\leq \sum_{j=0}^{d}{ki\choose j}\leq (1+ki)^d\leq Q.
$$
 Thus, (\ref{al:hyp}) applied to $\calQ_{i+1}$ tells us we may choose a symmetric $k$-ladder $(\vbar_{i+1},\cbar_{i+1})$ with $\cbar_{i+1}$ contained in a single part of $\calQ_{i+1}$.  In other words, $\cbar_{i+1}$ is indiscernible over $\ubar_1 \ldots \ubar_i$.  Note we have ensured (I)-(IV) hold at Step $i+1$. This completes our induction step of the construction.

 We have now constructed a sequence as in (\ref{al:seq}).  Assume its elements have indexing of the following forms:  $\ubar_i=(u_i^1,\ldots, u_i^k)$, $\vbar_i=(v_i^1,\ldots, v_i^k)$, etc.

For each $1\leq i<j\leq T$, because of (I), (II), and (IV),   $(\ubar_j,\bbar_j)$, $(\vbar_i,\cbar_i)$ and $x$ satisfy the hypotheses of Lemma \ref{lem:split} and thus satisfy either conclusion (i) or (ii) of Lemma \ref{lem:split}.  If for any $i<j$, we have conclusion (i), we are done. Thus we may assume that in each case, conclusion (ii) holds.  This means that for each $1\leq i<j\leq T$, there is some $1\leq p_{ij}\leq k$, some $0\leq t_{ij}< k$, and some $\alpha_{ij}\in \{0,1\}$ such that $(u_j^{p_{ij}},c_i^{t_{ij}})\in E^{\alpha_{ij}}$ and $(u_j^{p_{ij}},c_i^{t_{ij}+1})\in E^{1-\alpha_{ij}}$.  On the other hand, by construction, for each $1\leq i<j\leq T$ there is $\tau_{ij}\in \{0,1\}$ such that $\cbar_j\subseteq N_G^{\tau_{ij}}(u_i^{p_{ij}})$.  We highlight to the reader that the purpose of the sequences $\bbar_j$ and $\vbar_i$, and the indiscernibility between them, was to allow this application of  Lemma \ref{lem:split}.  The tuples $\ubar_1,\ldots, \ubar_T$ and $\cbar_1,\ldots, \cbar_T$ now satisfy the hypotheses of Lemma \ref{lem:extract}, which thus implies the existence of a symmetric $k$-ladder in $G$.
\qed

\vspace{2mm}

We can now immediately deduce Lemma \ref{lem:main2}, the version of our main lemma used in the preceding section to prove Theorem \ref{thm:main}.  

\vspace{2mm}

\noindent{\bf Proof of Lemma \ref{lem:main2}.}
Simply apply the contrapositive of Lemma \ref{lem:main} to the induced subgraph $(U,B; E\cap (U\times B))$ (recalling  Facts \ref{fact:mon} and \ref{fact:symladder}). 
\qed

\end{document}